\documentclass[11pt]{article}

\usepackage[a4paper,margin=1in]{geometry}
\usepackage{amsmath,amssymb,amsthm,mathtools}
\usepackage{bbm}
\usepackage{xcolor}
\usepackage{enumitem}
\usepackage{microtype}
\usepackage[hidelinks]{hyperref}
\usepackage{dsfont}

\usepackage{cleveref}   

\newcommand{\N}{\mathbb{N}}
\newcommand{\R}{\mathbb{R}}

\newcommand{\T}{\mathbb{T}}

\newtheorem{theorem}{Theorem}[section]
\newtheorem{proposition}[theorem]{Proposition}
\newtheorem{lemma}[theorem]{Lemma}

\newtheorem{definition}[theorem]{Definition}

\usepackage{geometry}
\title{Stam-type limit theorems for branching random walks on Galton–Watson trees}
\author{Nadia Fellin\thanks{%
Universität Innsbruck, Austria.
Email: \href{mailto:nadia.fellin@uibk.ac.at}{\texttt{nadia.fellin@uibk.ac.at}}.
}, Robin Kaiser\thanks{%
Technical University of Munich, Germany.
Email: \href{mailto:ro.kaiser@tum.de}{\texttt{ro.kaiser@tum.de}}.
}}
\date{\today}

\begin{document}
\maketitle

\begin{abstract}
We establish limit theorems for the empirical distributions of supercritical branching random walks on possibly non-transitive graphs. Our main result is a Stam-type central limit theorem for the empirical distribution of supercritical branching random walks on Galton-Watson trees, whose step distribution is a $\lambda$-biased random walk. The proof is based on a transfer-principle, which allows us to transfer limit theorems for random walks from arbitrary starting positions to Stam-type central limit theorems for supercritical branching random walks.
\end{abstract}



\section{Introduction}
Branching random walks (BRWs) combine the reproduction mechanism of branching processes with the spatial evolution of random walks. Let $G$ be a graph, $\pi$ an offspring distribution and $P$ a Markov transition kernel on $G$. A branching random walk starts with a single particle at some vertex $o\in G$. At each discrete time step, every particle produces a random number of offspring according to $\pi$, each of which independently takes a step according to $P$ from its parent's position. The parent is then removed, and the procedure is repeated independently for all particles. We denote by $\mathbb T_n$ the set of particles in generation $n$ and by $X_u\in G$ the position of a particle $u\in\mathbb T$. For classical references on branching processes, we refer to \cite{Harris1963}, while a comprehensive introduction to branching random walks can be found in \cite{Shi2015}.

Throughout, we consider supercritical branching random walks, meaning that the expected number of offspring satisfies $\rho:=\mathbb E_\pi[N]>1$. In this case, the normalized population sizes $W_n:=\rho^{-n}|\mathbb T_n|$ form a non-negative martingale and hence converge almost surely to a random variable $W$. Beyond the growth of the population, a fundamental question concerns the spatial distribution of its particles. This is described by the empirical counting measure
$
\widehat{M}_n:=\sum_{u\in\mathbb T_n}\delta_{X_u},
$
which records the number of particles at each location at time $n$. Since the expected population size grows as $\rho^n$, it is natural to normalize this measure by $\rho^{-n}$ and investigate its asymptotic behavior under suitable spatial rescaling.

The asymptotic behavior of branching random walks has been studied from several perspectives. While a substantial part of the literature focuses on extremal particle positions and their fluctuations, see for instance \cite{HuShi2009}, another natural direction concerns the collective spatial behavior of the population, such as questions about transience or recurrence of the branching process \cite{Gantert_transient}. In particular, one may ask to what extent classical limit theorems for random walks carry over to the empirical distribution of branching random walks.

A classical result in this direction was obtained by Stam \cite{Stam66}, who resolved a conjecture of Harris \cite{Harris1963} concerning the empirical distribution of supercritical branching random walks on the real line. Under suitable moment assumptions, Stam established a central limit theorem showing that, after appropriate centering and rescaling, the empirical distribution converges to a Gaussian measure multiplied by the limit $W$ of the population martingale. This result has recently been extended to transitive graphs in \cite{KKSH_limit_thms}. The assumption of transitivity provides a homogeneous spatial structure, raising the question of whether such symmetry is essential for the asymptotic behavior of the empirical distribution. In particular, it is natural to ask whether similar limit theorems can be established on more general, possibly inhomogeneous graphs.

An important observation is that the descendants of different particles evolve as independent branching random walks, started from potentially different locations on the underlying graph. This suggests that the crucial property may not be transitivity itself, but rather the existence of a common scaling limit for the underlying random walk, independently of its starting position.

More precisely, let $(Y_n^x)_{n\geq 0}$ denote a random walk on $G$ with transition kernel $P$, started at $x\in G$, and let $d$ be the graph distance on $G$. Suppose there exist constants $\mu\in\mathbb R$, $\sigma>0$ and a probability measure $\nu$ on $\mathbb R$ such that, for every $x\in G$,

$$
\frac{d(x,Y_n^x)-n\mu}{\sigma\sqrt n}
\xrightarrow[n\to\infty]{\mathcal D}\nu.
$$

Here, the normalization and the limiting distribution are independent of the starting vertex $x$. Our first main result shows that this assumption is sufficient to obtain a corresponding limit theorem for the empirical distribution of a supercritical branching random walk with finite offspring variance, without requiring transitivity of the underlying graph.

\begin{theorem}[Transfer principle for supercritical BRW]\label{thm:main1}
    Let $G$ be a countable connected graph, $P$ a Markov transition kernel on $G$, and $\pi$ an offspring distribution with mean $\rho>1$ and finite second moment. Suppose that there exist $\mu\in\mathbb R$, $\sigma>0$, and a probability measure $\nu$ on $\mathbb R$ such that, for every $x\in G$,
    $$
    \frac{d(x,Y_n^x)-n\mu}{\sigma\sqrt n}
    \xrightarrow[n\to\infty]{\mathcal D}\nu.
    $$
    Then, for every $x\in G$, the branching random walk $(X_u)_{u\in\mathbb T}$ with offspring distribution $\pi$ and transition kernel $P$, started at $x$, satisfies
    $$
    \frac{1}{\rho^n}\sum_{u\in\mathbb T_n}
    \delta_{\frac{d(x,X_u)-n\mu}{\sigma\sqrt n}}
    \xrightarrow[n\to\infty]{\mathbb P\text{-weak}} W\nu,
    $$
    where $W=\lim_{n\to\infty}\rho^{-n}|\mathbb T_n|$ denotes the limit of the population martingale. Here, convergence is understood as weak convergence of finite measures in probability.
\end{theorem}

Theorem \ref{thm:main1} establishes a general connection between the asymptotic behavior of a random walk and the empirical distribution of the corresponding branching random walk, without imposing any transitivity assumption on the underlying graph. Moreover, the limiting distribution $\nu$ need not be Gaussian. The theorem therefore provides a general framework for studying the empirical distributions of branching random walks on inhomogeneous graphs.

A natural class of such graphs is given by Galton–Watson trees. Their random branching structure produces a spatially inhomogeneous environment, in which the transition probabilities of a random walk depend on the local structure of the tree. We consider $\lambda$-biased random walks on Galton-Watson trees: for $\lambda>0$, the $\lambda$-biased random walk moves from a non-root vertex with $k$ children to its parent with probability $\lambda/(\lambda+k)$, and to each of its children with probability $1/(\lambda+k)$.

Peres and Zeitouni \cite{PZ08} established quenched limit theorems for $\lambda$-biased random walks on Galton–Watson trees. Their results reveal two distinct regimes we want to consider for our BRW setting. To apply Theorem \ref{thm:main1}, we show that, for almost every realization of the Galton–Watson tree, the same central limit theorem holds from every fixed starting vertex. This allows us to apply the transfer principle conditionally on the underlying tree and obtain our second main result.

\begin{theorem}[Stam-type limit theorems for Galton-Watson trees]\label{thm:main2}
    Let $T_{\mathrm{GW}}$ be a Galton-Watson tree rooted at $r$,
    with offspring distribution $(p_k)_{k\geq 0}$ satisfying
    $
    p_0=0$ and $
    m:=\sum_{k\geq 0} k p_k>1,
    $
    and admitting a finite exponential moment.
    Let $\pi$ be an offspring distribution with mean
    $\rho>1$ and finite second moment. Fix $0<\lambda\leq m$, and consider a branching
    random walk $(X_u)_{u\in\mathcal T}$ on $T_{\mathrm{GW}}$,
    starting at $r$, whose underlying motion is the
    $\lambda$-biased random walk.

Then there exist deterministic constants
$v_\lambda\geq 0$ and $\sigma_\lambda>0$, with
$v_\lambda>0$ for $\lambda<m$ and $v_m=0$, such that,
for almost every realization
of $T_{\mathrm{GW}}$,
$$
    \frac{1}{\rho^n}
    \sum_{u\in\mathcal T_n}
    \delta_{\frac{|X_u|-nv_\lambda}
    {\sigma_\lambda\sqrt n}}
    \xrightarrow[n\to\infty]{\mathbb P\text{-weak}}
    W\nu_\lambda,
$$
where $|x|=d_{T_{\mathrm{GW}}}(r,x)$, $d_{T_{\mathrm{GW}}}$ is the graph distance on $T_{\mathrm{GW}}$ and
$$
    \nu_\lambda=
    \begin{cases}
        \mathcal N(0,1), & 0<\lambda<m,\\[2mm]
        \mathcal L(|Z|), & \lambda=m,
    \end{cases}
$$
with $Z\sim\mathcal N(0,1)$ and $\mathcal{L}(|Z|)$ denoting the law of $|Z|$. Here, $W$ denotes the limit of the population martingale.
Convergence is understood as weak convergence of
finite measures in probability under the quenched
law of the branching random walk.
\end{theorem}

The proofs of our main results rely on two ingredients. First, we establish the transfer principle of Theorem \ref{thm:main1} using a second-moment argument based on the genealogical structure of the branching random walk. Second, we extend the quenched invariance principles of \cite{PZ08} to arbitrary starting vertices on Galton–Watson trees. In the transient regime, this is achieved by considering the random walk after its last visit to a given level, whereas in the critical regime, the extension follows from recurrence and the strong Markov property. Combining these two steps yields Theorem \ref{thm:main2}.

\textbf{Outline of the paper.} In Section \ref{sec:prelim} we will introduce branching random walks, $\lambda$-biased random walks and all necessary concepts and results needed to prove our two main theorems. In Section \ref{sec:transfer}, we will prove Theorem \ref{thm:main1}, and finally in Section \ref{sec:GW} we will apply the transfer principle to Galton-Watson trees as the underlying state space.

\section{Preliminaries}\label{sec:prelim}

\textbf{Galton-Watson trees.}
Two independent Galton-Watson trees arise in our paper. The genealogical tree $\mathbb T$
records the ancestral relations between particles, while the spatial
tree $T_{\mathrm{GW}}$ describes the environment in which they move.
We use $u,w$ for particles in $\mathbb T$ and $x,y$ for vertices of
the spatial tree.

The genealogical tree has offspring distribution $\pi$. Let $N$ have
law $\pi$ and suppose that $\rho:=\mathbb E_\pi[N]>1$ and
$\mathbb E_\pi[N^2]<\infty$. We denote by $\mathbb T_n$ the set of
particles in generation $n$. The population martingale
$W_n:=\rho^{-n}|\mathbb T_n|$ satisfies
$
 \sup_{n\geq 0}\mathbb E[W_n^2]<\infty.
$
Consequently, $W_n$ converges almost surely and in $L^2$ to a random
variable $W$ with $\mathbb E[W]=1$. Since the second moment assumption
implies $\mathbb E_\pi[N\log^+N]<\infty$, the Kesten--Stigum theorem
\cite{KS66} yields $W>0$ almost surely on survival.

The spatial tree $T_{\mathrm{GW}}$ is rooted at $r$ and has offspring
distribution $(p_k)_{k\geq 0}$ satisfying
\[
 p_0=0,\qquad m:=\sum_{k\geq 0}kp_k>1,\qquad
 \sum_{k\geq 0}\beta^kp_k<\infty\quad\text{for some }\beta>1.
\]
For a fixed realization $T$ of $T_{\mathrm{GW}}$, we write $d_T$ for
the graph distance on $T$ and $|x|:=d_T(r,x)$ for the depth of $x$.
We denote by $k_x$ the number of children of $x$ and by $x^-$ its
parent if $x\ne r$. The subtree rooted at $x$ consisting of $x$ and
all its descendants is denoted by $T_x$. Since $p_0=0$, almost surely
every such subtree is infinite. By the branching property, conditional
on the spatial tree up to and including level $j$, the subtrees
$((T_{\mathrm{GW}})_x)_{|x|=j}$ are independent copies of $T_{\mathrm{GW}}$.

\textbf{$\lambda$-biased random walks.}
Fix $\lambda>0$. The $\lambda$-biased random walk on $T$ is the
nearest-neighbour Markov chain with transition probabilities
\[
 P(x,x^-)=\frac{\lambda}{\lambda+k_x},\qquad
 P(x,y)=\frac{1}{\lambda+k_x}
\]
for $x\ne r$ and each child $y$ of $x$. At the root, the walk chooses
each child with probability $1/k_r$. In particular, a walk on $T$
started at $x\ne r$ may step to $x^-$, whereas a walk on $T_x$ started
at its root $x$ chooses a child uniformly. At every strict descendant
of $x$ the two transition kernels agree.

For $\mathbb P_{\mathrm{GW}}$-almost every $T$, the walk is transient
when $0<\lambda<m$ and recurrent when $\lambda\geq m$
\cite{Lyons_rec_trans}. Its speed $v_\lambda:=\lim_{n\to\infty}|Y_n|/n$
exists almost surely and is deterministic. It is positive for
$0<\lambda<m$ and vanishes for $\lambda\geq m$ \cite{LPP96}.

We restrict attention to $0<\lambda\leq m$. Let $(B_t)_{t\geq 0}$ be a
standard Brownian motion. By the quenched invariance principles of
Peres and Zeitouni \cite[Theorems~1 and~3]{PZ08}, there exists a
deterministic constant $\sigma_\lambda>0$ such that, for
$\mathbb P_{\mathrm{GW}}$-almost every $T$, under $\mathbb P_T^r$,
\[
 \left(\frac{d_T(r,Y_{\lfloor nt\rfloor})-v_\lambda nt}
                  {\sigma_\lambda\sqrt n}\right)_{t\geq 0}
 \xrightarrow[n\to\infty]{D}
 \begin{cases}
 (B_t)_{t\geq 0}, & 0<\lambda<m,\\
 (|B_t|)_{t\geq 0}, & \lambda=m.
 \end{cases}
\]
At time one, the corresponding limiting distributions are
$\nu_\lambda=\mathcal N(0,1)$ for $0<\lambda<m$ and
$\nu_m=\mathcal L(|Z|)$ for $Z\sim\mathcal N(0,1)$.

\textbf{Branching random walks.}
Let $G$ be a countable connected graph with graph distance $d$ and
Markov transition kernel $P$. We write $(Y_n^x)_{n\geq 0}$ for the
Markov chain with kernel $P$ started at $x\in G$. For a bounded
function $f\colon G\to\mathbb R$, we use the notation
$P^nf(x):=\mathbb E[f(Y_n^x)]$.

For the branching random walk $(X_u)_{u\in\mathbb T}$ started with one
particle at $x$, we denote expectation by $\mathbb E_x$. Given the
genealogy, each child independently takes one step from its parent's
position according to $P$. The many-to-one identity reads
\[
 \mathbb E_x\!\left[\sum_{u\in\mathbb T_n} f(X_u)\right]
 =\rho^n P^nf(x).
\]
For distinct particles $a,b\in\mathbb T_n$, we write $a\wedge b$ for
the generation of their most recent common ancestor. We write $a>w$
if $a$ is a strict descendant of $w$.

In the introduction, $\widehat{M}_n=\sum_{u\in\mathbb T_n}\delta_{X_u}$ denotes
the empirical counting measure on $G$. In the proof of the transfer
principle, we use $M_n$ for the corresponding normalized and rescaled
measure on $\mathbb R$. With $o$ denoting the starting vertex, this
convention gives
\[
 M_n=\frac{1}{\rho^n}\sum_{u\in\mathbb T_n}
 \delta_{\frac{d(o,X_u)-n\mu}{\sigma\sqrt n}}.
\]
For a finite Borel measure $\eta$ on $\mathbb R$ and a bounded measurable
function $g$, we write $\mathbb E_\eta[g]:=\int g\,d\eta$.
In particular, $\mathbb E_{M_n}[1]=W_n$.

\section{Transfer principle}\label{sec:transfer}

In this section we prove Theorem \ref{thm:main1}. To this end, we first show via an application of the many-to-two formula that integrals over a suitable choice of test functions converge to the desired integral of the limiting measure $W\nu$. We then use this convergence result together with a convergence-determining family of test functions to show weak convergence of the empirical distribution in probability. As a first step, we prove the main ingredient in our proof: the second moment identity.

\begin{lemma}\label{lem:second-moment}
Let $(X_u)_{u \in \T}$ be a branching random walk on $G$ starting at $x\in G$ with mean offspring number $\rho>1$ and finite second moment. If $f$ is a real valued and bounded measurable function, then the following second moment identity holds
\begin{equation*}
    \mathbb{E}_x\Big|\rho^{-n}\sum_{u\in \T_n}f(X_u)\Big|^2=
    \rho^{-n}P^n(f^2)(x)+\frac{\mathbb{E}_\pi[N(N-1)]}{\rho^2}\sum_{j=0}^{n-1}\rho^{-j}P^j[(P^{n-j}f)^2](x).
\end{equation*}
\end{lemma}
\begin{proof}
For ease of notation let us set $s:=\mathbb{E}_{\pi}[N(N-1)]$. Let us choose $j\in\{0,...,n-1\}$ and a particle $w\in\mathbb{T}_j$ in the $j$-th generation. Conditioning on $X_w=z$ for some $z\in G$, and summing over all pairs of particles in generation $n$ whose most recent common ancestor is $w$, we obtain
$$\mathbb{E}\left[\sum_{a\neq b , a,b>w}f(X_a)f(X_b)\Big\vert X_w=z\right]=s \rho^{2(n-j-1)}(P^{n-j}f(z))^2.$$
Summing over all $w\in\mathbb{T}_j$ and taking the average over their positions $X_w$ we thus see
$$\mathbb{E}_x\left[\sum_{a\wedge b=j}f(X_a)f(X_b)\right]=s\rho^{2n-j-2}P^j(P^{n-j}f)^2(x),$$
where $a\wedge b$ denotes the generation of the most recent common ancestor. By expanding the square, and grouping particles along the generation of their most common recent ancestor we now obtain
$$\mathbb{E}_x\Big|\rho^{-n}\sum_{u\in \T_n}f(X_u)\Big|^2=\rho^{-n}P^n(f^2)(x)+\frac{s}{\rho^2}\sum_{j=0}^{n-1}\rho^{-j}P^j(P^{n-j}f)^2(x),$$
where the first term on the right-hand side comes from the diagonal terms.
\end{proof}

Using the previous lemma, we next show convergence of integrals of suitable test functions, which will be crucial for proving weak convergence as claimed in Theorem \ref{thm:main1}.

\begin{lemma}\label{lem:L2-conv}
Suppose that the offspring distribution $\pi$ has mean
$\rho>1$ and finite second moment. Suppose further that
there exist $\mu\in\mathbb{R}$, $\sigma>0$, and a probability
measure $\nu$ on $\mathbb{R}$ such that, for every $x\in G$,
$$
    \frac{d(x,Y_n^x)-n\mu}{\sigma\sqrt{n}}
    \xrightarrow[n\to\infty]{D} \nu.
$$
Then, for every bounded continuous function
$g:\mathbb{R}\to\mathbb{R}$ it holds that
$
    \mathbb{E}\left[
        \left|\mathbb{E}_{M_n}[g]
        -W\mathbb{E}_{\nu}[g]\right|^2
    \right]
$ goes to $0$.
In particular, convergence of integrals of bounded continuous test functions also holds in $L^1$.
\end{lemma}

\begin{proof}
Fix a bounded continuous function $g$ and define
$$
    f_n(y):=
    g\left(\frac{d(o,y)-n\mu}{\sigma\sqrt{n}}\right)
    -\mathbb{E}_{\nu}[g].
$$
Since
$
    \mathbb{E}_{M_n}[g]-W_n\mathbb{E}_{\nu}[g]
    =\rho^{-n}\sum_{u\in T_n}f_n(X_u),
$
the second-moment identity of Lemma \ref{lem:second-moment} gives
\begin{align*}
    \mathbb{E}\left[
        \left|\mathbb{E}_{M_n}[g]
        -W_n\mathbb{E}_{\nu}[g]\right|^2
    \right]
    =
    \rho^{-n}P^n f_n^2(o)
    +\frac{\mathbb{E}_{\pi}[N(N-1)]}{\rho^2}
    \sum_{j=0}^{n-1}\rho^{-j}
    P^j[(P^{n-j}f_n)^2](o).
\end{align*}
Looking at the first term on the right-hand side, we use boundedness of $g$, which implies boundedness of $f_n$, as well as $\rho>1$ to see that it converges to $0$. To control the second term, fix $j\geq 0$ and $x\in G$.
By the reverse triangle inequality,
$$
    \left|
        \frac{d(o,Y_{n-j}^x)-n\mu}{\sigma\sqrt{n}}
        -
        \sqrt{\frac{n-j}{n}}
        \frac{d(x,Y_{n-j}^x)-(n-j)\mu}
             {\sigma\sqrt{n-j}}
    \right|
    \leq
    \frac{d(o,x)+j|\mu|}{\sigma\sqrt{n}}.
$$
Thus, by the assumptions of this lemma combined with Slutsky's theorem, we obtain
$$
    \frac{d(o,Y_{n-j}^x)-n\mu}{\sigma\sqrt{n}}
    \xrightarrow[n\to\infty]{D}\nu,
$$
and hence $P^{n-j}f_n(x)\to 0$. By dominated convergence, it follows for every
fixed $j\geq 0$ that $P^j[(P^{n-j}f_n)^2](o)\longrightarrow 0.$ Moreover, since
$
    \rho^{-j}P^j[(P^{n-j}f_n)^2](o)
    \leq 4\|g\|_\infty^2\rho^{-j},
$
another application of dominated convergence yields
\[
    \sum_{j=0}^{n-1}\rho^{-j}
    P^j[(P^{n-j}f_n)^2](o)\longrightarrow 0.
\]
Consequently, $\left\|\mathbb{E}_{M_n}[g]-W_n\mathbb{E}_{\nu}[g]\right\|_{L^2}\longrightarrow 0.$ Finally, since $\pi$ has finite second moment, the
population martingale satisfies $W_n\to W$ in $L^2$.
The claim therefore follows from the triangle inequality. The claimed $L^1$ convergence follows from a standard application of Hölder's inequality.
\end{proof}

Since the space of finite Borel measures on $\mathbb{R}$, equipped with the topology of weak convergence, admits a countable convergence-determining family of bounded continuous functions, convergence of the empirical integrals in $L^1$ implies weak convergence in probability. Indeed, applying a diagonal subsequence argument to such a family yields an almost surely weakly convergent further subsequence of every subsequence, which proves the claim.

\begin{proof}[Proof of Theorem \ref{thm:main1}]
    Let us choose a countable family $(f_j)_{j\in\N}$ of bounded test functions, such that $\int f_j dM_n\to W\int f_jd\nu$ for all $j\in\N$ implies weak convergence of the sequence $(M_n)_{n\in\N}$ to $W\nu$.

    Given a subsequence $(n_k)_{k\in\N}$, we now construct a sub-subsequence in the following. Fix integers $k_1<k_2<k_3...$ such that for all $i\in\N$ it holds that
    $$\mathbb{E}\left\vert\int f_j dM_{n_{k_i}}-W\int f_j d\nu\right\vert \leq 2^{-i}\hspace{1cm}\text{for all $1\leq j\leq i$}.$$
    Here, we have used $L^1$-convergence of bounded test functions as proved in Lemma \ref{lem:L2-conv}. Along the sequence $(n_{k_i})_{i\in\N}$ we now have that
    $$\int f_j dM_{n_{k_i}}\xrightarrow{i\to\infty}W\int f_j d\nu\hspace{1cm}\text{almost surely for all $j\in\N$}.$$
    Since the family $(f_j)_{j\in\N}$ is convergence-determining, we have that $(M_{n_{k_i}})_{i\in\N}$ converges weakly to $W\nu$ almost surely. By the subsequence-convergence characterization, we thus obtain that $(M_n)_{n\in\N}$ converges weakly to $W\nu$ in probability, which proves the claim.
\end{proof}

\section{Stam-type limit theorems on Galton-Watson trees}\label{sec:GW}

In this section, we prove Theorem \ref{thm:main2}
by applying the transfer principle established in
Theorem \ref{thm:main1} to branching random walks
on Galton-Watson trees. To this end, we consider a
spatial Galton-Watson tree $T_{\mathrm{GW}}$ with
offspring distribution $(p_k)_{k\geq 0}$ satisfying
the assumptions of Theorem \ref{thm:main2}.
We denote its law by $\mathbb P_{\mathrm{GW}}$.
For a fixed realization $T$ of the tree, let
$\mathbb P_T^x$ denote the quenched law of the
$\lambda$-biased random walk $(Y_n^x)_{n\geq 0}$
started at $x\in T$.

By Theorem \ref{thm:main1}, it suffices to establish
a common scaling limit for the underlying random walk
from every starting vertex. The quenched invariance principles of Peres and
Zeitouni \cite{PZ08} establish these limits for
random walks started at the root of the
Galton-Watson tree. Our task is therefore to extend
their results to arbitrary starting vertices.
We treat the transient regime $0<\lambda<m$ and
the critical regime $\lambda=m$ separately,
as the arguments rely on different properties
of the underlying random walk.

\subsection{The transient regime ($\lambda<m$)}

We first consider the transient regime $0<\lambda<m$,
in which the $\lambda$-biased random walk has positive
speed. Let $v=v_\lambda>0$ and $\sigma=\sigma_\lambda>0$
denote the deterministic constants appearing in the
quenched invariance principle \cite{PZ08}. The main difficulty in extending this result to
arbitrary starting vertices is that a random walk
started at $x\in T$ may leave the descendant subtree
rooted at $x$. However, transience implies that the
walk eventually escapes every finite subset of the
tree. In particular, after its last visit to the
level of its starting vertex, the walk remains
forever in a descendant subtree.

We exploit this observation by studying the random
walk conditioned never to return to the parent of
its starting vertex. Since the descendant subtrees
of a Galton-Watson tree again have the same offspring
distribution, the invariance principle of \cite{PZ08} applies to each of them, almost surely.
We first formalize this property through the
following notion of good trees.

\begin{definition}[Good trees]
    A locally finite, rooted tree $S$ with root $r$ is called good, if it has the following two properties:
    \begin{enumerate}
        \item The $\lambda$-biased random walk on $S$ is transient.
        \item If $(Y_n)_{n\in\N}$ denotes a $\lambda$-biased random walk on $S$ with $Y_0=r$, then $(\frac{d_S(r,Y_{\lfloor nt\rfloor})-vnt}{\sigma\sqrt{n}})_{t\geq 0}$ converges in law to a standard Brownian motion $(B_t)_{t\geq 0}$.
    \end{enumerate}
\end{definition}
By the results of \cite{PZ08}, under the assumptions
of Theorem~\ref{thm:main2}, the
Galton-Watson tree $T_{\mathrm{GW}}$ is
good almost surely. Our first goal is to show, that for almost every Galton-Watson tree all its descendant subtrees are good as well.

\begin{lemma}\label{lem:good-subtrees}
    There exists a measurable set
$\mathcal T_{\mathrm{good}}$ of rooted trees
such that $\mathbb P_{\mathrm{GW}}(T_{\mathrm{GW}}\in\mathcal T_{\mathrm{good}})=1,$ and for every $T\in\mathcal T_{\mathrm{good}}$
and every vertex $x\in T$, the descendant
subtree $T_x$, rooted at $x$, is good.
\end{lemma}

\begin{proof}
Let $\mathcal U=\bigcup_{n\geq 0}\mathbb N^n$ denote the set of Ulam--Harris labels, with
$\mathbb N^0=\{\varnothing\}$. For any fixed $u\in\mathcal U$, conditional
on $u\in T_{\mathrm{GW}}$, the descendant
subtree $(T_{\mathrm{GW}})_u$ has the same
distribution as $T_{\mathrm{GW}}$.
Since $T_{\mathrm{GW}}$ is good almost
surely, we obtain $\mathbb P_{\mathrm{GW}}\bigl(u\in T_{\mathrm{GW}},(T_{\mathrm{GW}})_u\text{ is not good}\bigr)=0.$ Since $\mathcal U$ is countable,
\begin{align*}
&\mathbb P_{\mathrm{GW}}\bigl(
    \exists x\in T_{\mathrm{GW}}:
    (T_{\mathrm{GW}})_x
    \text{ is not good}
    \bigr)\leq
\sum_{u\in\mathcal U}
\mathbb P_{\mathrm{GW}}
\bigl(
    u\in T_{\mathrm{GW}},
    (T_{\mathrm{GW}})_u
    \text{ is not good}
    \bigr)
=0.
\end{align*}
This proves the claim.
\end{proof}

The preceding lemma ensures that the quenched
invariance principle holds on every descendant
subtree of almost every Galton-Watson tree. In order to apply this observation to a walk
started at an arbitrary vertex, we need to
consider trajectories that remain inside a
given descendant subtree. The following
lemma shows that conditioning the walk never
to visit the parent of its starting vertex
does not change the limiting fluctuations.

\begin{lemma}\label{lem:never_return}
Let $S$ be a good tree with root $r$.
Construct an augmented tree $\widehat S$ by
attaching an additional vertex $r^-$ to $r$. Let $(\widehat Y_n)_{n\geq 0}$ be the random
walk on $\widehat S$, started at $r$, which
follows the usual $\lambda$-biased transition
rule at every vertex of $S$ and moves
deterministically from $r^-$ to $r$. Denote its law by $\widehat{\mathbb{P}}_r$. Define
\[
    A:=\{\tau_{r^-}=\infty\},
    \qquad
    \tau_{r^-}
    :=\inf\{n\geq 0:\widehat Y_n=r^-\}.
\]

Then $\widehat{\mathbb P}_r(A)>0$.
Moreover, under the conditional law
$\widehat{\mathbb P}_r(\,\cdot\mid A)$,
\[
    \left(
    \frac{d_S(r,\widehat Y_{\lfloor nt\rfloor})
    -vnt}{\sigma\sqrt n}
    \right)_{t\geq 0}
    \xrightarrow[n\to\infty]{\mathcal D}
    (B_t)_{t\geq 0},
\]
where $(B_t)_{t\geq 0}$ is a standard
Brownian motion.
\end{lemma}
\begin{proof}
We first show that the augmented walk
satisfies the same functional CLT as the
ordinary $\lambda$-biased random walk on $S$. Delete from the trajectory of $(\widehat Y_n)_{n\geq 0}$ all excursions
of the form
\[
    r\longrightarrow r^-\longrightarrow r.
\]
The resulting embedded process
$(Y_n)_{n\geq 0}$ is an ordinary
$\lambda$-biased random walk on $S$. Since $S$ is good, this walk is transient
and hence visits $r$ only finitely many
times almost surely. At every visit to
$r$, the number of excursions to $r^-$
before moving to a child of $r$ is
geometrically distributed and almost
surely finite. Consequently, the total number $D$
of visits of the augmented walk to
$r^-$ satisfies $D<\infty$ almost surely.

Let $\widehat h(y):=d_{\widehat S}(r,y)$ for $y\in\widehat S$. Notice that $\widehat h(y)=d_S(r,y)$ for every $y\in S$. Since deleting an excursion removes
exactly two steps, the paths can be
coupled so that, for every $T_0<\infty$ that $\sup_{0\leq t\leq T_0}\left|\widehat h(\widehat Y_{\lfloor nt\rfloor})-d_S(r,Y_{\lfloor nt\rfloor})\right|\leq 2D+1$. Therefore,
\[
    \sup_{0\leq t\leq T_0}
    \frac{
    \left|
    \widehat h(\widehat Y_{\lfloor nt\rfloor})
    -d_S(r,Y_{\lfloor nt\rfloor})
    \right|
    }{\sigma\sqrt n}
    \longrightarrow 0
    \qquad\text{almost surely}.
\]

Since $S$ is good, it follows that
\[
    \left(
    \frac{
    \widehat h(\widehat Y_{\lfloor nt\rfloor})
    -vnt}{\sigma\sqrt n}
    \right)_{t\geq 0}
    \xrightarrow[n\to\infty]{\mathcal D}
    (B_t)_{t\geq 0}.
\]

We next show that
$\widehat{\mathbb P}_r(A)>0$.
By transience of the ordinary walk
on $S$, there exists a child $z$
of $r$ such that $\mathbb P_S^z(\tau_r=\infty)>0$.
The augmented walk has positive
probability of moving from $r$ to
$z$ in its first step and then never
returning to $r$. On this event,
$r^-$ is never visited. Hence $\widehat{\mathbb P}_r(A)>0$.

It remains to establish the functional
CLT under the conditional law
$\widehat{\mathbb P}_r(\,\cdot\mid A)$. Let $\theta_0=0$, and for $j\geq 1$,
let $\theta_j$ denote the time at
which the augmented walk returns
from its $j$-th visit to $r^-$
to the vertex $r$.
We set $\theta_j=\infty$ if
fewer than $j$ such visits occur. Since $D<\infty$ almost surely,
$\theta_D<\infty$ almost surely.
Define the shifted process $Y_n^*:=\widehat Y_{\theta_D+n}$ for $n\geq 0$. We claim that
\[
    \mathcal L((Y_n^*)_{n\geq 0})
    =
    \widehat{\mathbb P}_r
    \bigl(
    (\widehat Y_n)_{n\geq 0}\in\cdot
    \mid A
    \bigr).
\]

To see this, let $F$ be a bounded
measurable functional of the path.
By decomposing according to
$D=j$ and applying the strong Markov
property at the stopping times
$\theta_j$, we obtain
\begin{align*}
\widehat{\mathbb E}_r
\left[F((Y_n^*)_{n\geq 0})\right]
&=
\sum_{j=0}^{\infty}
\widehat{\mathbb P}_r(\theta_j<\infty)
\widehat{\mathbb E}_r
\left[
F((\widehat Y_n)_{n\geq 0})
\mathbf 1_A
\right].
\end{align*}

Taking $F\equiv 1$ gives $\sum_{j=0}^{\infty}\widehat{\mathbb P}_r(\theta_j<\infty)=\widehat{\mathbb P}_r(A)^{-1}$. Consequently,
\[
    \widehat{\mathbb E}_r
    \left[F((Y_n^*)_{n\geq 0})\right]
    =
    \widehat{\mathbb E}_r
    \left[
    F((\widehat Y_n)_{n\geq 0})
    \mid A
    \right],
\]
proving the claim. Finally, the function $\widehat h$
changes by at most one along each
step of the augmented walk.
Since $\theta_D<\infty$ almost surely
and $Y_n^*\in S$ for every $n\geq 0$,
we have
\[
    \sup_{0\leq t\leq T_0}
    \left|
    d_S(r,Y_{\lfloor nt\rfloor}^*)
    -
    \widehat h(\widehat Y_{\lfloor nt\rfloor})
    \right|
    \leq \theta_D.
\]

Thus,
\[
    \sup_{0\leq t\leq T_0}
    \frac{
    \left|
    d_S(r,Y_{\lfloor nt\rfloor}^*)
    -
    \widehat h(\widehat Y_{\lfloor nt\rfloor})
    \right|
    }{\sigma\sqrt n}
    \longrightarrow 0
    \qquad\text{almost surely}.
\]

Since the augmented walk satisfies
the functional CLT, the same
convergence holds for $(Y_n^*)_{n\geq 0}$. By the equality in distribution
established above, this is precisely
the functional CLT for the augmented
walk conditioned on $A$.
\end{proof}

We are now ready to extend the quenched invariance
principle to arbitrary starting vertices. The key observation is that, by transience, a
random walk started at an arbitrary vertex $x$
eventually leaves the level of $x$ for the last
time. From that moment onward, it remains in a
descendant subtree, where we can apply the
preceding lemmas.

\begin{proposition}\label{prop:good_tree_CLT}
Let $\mathcal T_{\mathrm{good}}$ be the set of
trees from Lemma \ref{lem:good-subtrees}.
Then, for every $T\in\mathcal T_{\mathrm{good}}$
and every $x\in T$, the $\lambda$-biased
random walk $(Y_n^x)_{n\geq 0}$ started at
$x$ satisfies
\[
    \left(
    \frac{d_T(x,Y_{\lfloor nt\rfloor}^x)-vnt}
    {\sigma\sqrt n}
    \right)_{t\geq 0}
    \xrightarrow[n\to\infty]{\mathcal D}
    (B_t)_{t\geq 0}
\]
under $\mathbb P_T^x$, where $(B_t)_{t\geq 0}$
is a standard Brownian motion. In particular,
\[
    \frac{d_T(x,Y_n^x)-vn}{\sigma\sqrt n}
    \xrightarrow[n\to\infty]{\mathcal D}
    \mathcal N(0,1).
\]
\end{proposition}
\begin{proof}
    Fix $T\in\mathcal T_{\mathrm{good}}$
and $x\in T$, and set $\ell:=d_T(r,x)$. Since $T$ is locally finite, the set of
vertices at distance $\ell$ from $r$ is
finite. Moreover, the $\lambda$-biased
random walk on $T$ is transient and
irreducible. Consequently, the walk
eventually leaves every finite set,
and hence $d_T(r,Y_n^x)\longrightarrow\infty$ almost surely. In particular, the last visit time
to level $\ell$, defined by $\tau:=\sup\{n\geq 0:d_T(r,Y_n^x)=\ell\}$ is almost surely finite.

Since the random walk is nearest-neighbor,
at time $\tau+1$ it must be at level
$\ell+1$. Furthermore, from this time
onward the walk remains in the descendant
subtree rooted at $Y_{\tau+1}^x$. For $k\geq 0$ and $z\in T$ with
$d_T(r,z)=\ell+1$, define
$
    E_{k,z}:=
    \{\tau=k,\ Y_{k+1}^x=z\}.
$
These events form a countable partition
of an event of full $\mathbb P_T^x$-measure.

Fix $k$ and $z$ such that
$\mathbb P_T^x(E_{k,z})>0$.
By the Markov property at time $k+1$,
the conditional law of
$(Y_{k+1+n}^x)_{n\geq0}$ given $E_{k,z}$
coincides with the law of the
$\lambda$-biased random walk started at
$z$, conditioned never to visit its
parent $z^-$. Since $T_z$ is good, Lemma~\ref{lem:never_return}
implies that, under
$\mathbb P_T^x(\,\cdot\mid E_{k,z})$,
\[
    \left(
    \frac{
    d_T(z,Y_{k+1+\lfloor nt\rfloor}^x)-vnt
    }{\sigma\sqrt n}
    \right)_{t\geq0}
    \xrightarrow[n\to\infty]{\mathcal D}
    (B_t)_{t\geq0}.
\]

Since $x$ is at level $l$ and $z$ is at level $l+1$, the vertex $x$
does not belong to $T_z$.
Consequently, for every $y\in T_z$,
the unique path from $x$ to $y$
passes through $z$, and hence $d_T(x,y)=d_T(x,z)+d_T(z,y)$. On $E_{k,z}$, the walk remains in
$T_z$ after time $k+1$. Therefore, $d_T(x,Y_{k+1+j}^x)=d_T(x,z)+d_T(z,Y_{k+1+j}^x)$ for every $j\geq 0$. Moreover, since the random walk is
nearest-neighbor it holds $|d_T(x,Y_j^x)-d_T(x,Y_{k+1+j}^x)|\leq k+1.$ Combining these observations, we obtain
for every $T_0<\infty$,
\begin{align*}
&\sup_{0\leq t\leq T_0}\Bigg|\frac{d_T(x,Y_{\lfloor nt\rfloor}^x)-vnt}{\sigma\sqrt n}-\frac{d_T(z,Y_{k+1+\lfloor nt\rfloor}^x)-vnt}{\sigma\sqrt n}\Bigg|
\leq
\frac{k+1+d_T(x,z)}{\sigma\sqrt n}\longrightarrow0.
\end{align*}

By Lemma \ref{lem:never_return}
and Slutsky's theorem, it follows that
\[
    \left(
    \frac{
    d_T(x,Y_{\lfloor nt\rfloor}^x)-vnt
    }{\sigma\sqrt n}
    \right)_{t\geq0}
    \xrightarrow[n\to\infty]{\mathcal D}
    (B_t)_{t\geq0}
\]
under $\mathbb P_T^x(\,\cdot\mid E_{k,z})$. It remains to remove the conditioning. Define
\[
    Z_n:=
    \left(
    \frac{
    d_T(x,Y_{\lfloor nt\rfloor}^x)-vnt
    }{\sigma\sqrt n}
    \right)_{t\geq0}.
\]
Let $F$ be any bounded continuous path
functional. By the partition $(E_{k,z})_{k,z}$,
\[
    \mathbb E_T^x[F(Z_n)]
    =
    \sum_{k,z}
    \mathbb P_T^x(E_{k,z})
    \mathbb E_T^x[F(Z_n)\mid E_{k,z}],
\]
where the sum is restricted to events
of positive probability. For every such $E_{k,z}$,
the conditional functional CLT yields $\mathbb{E}_T^x[F(Z_n)\mid E_{k,z}]\rightarrow\mathbb E[F(B)].$ Since $F$ is bounded and $\sum_{k,z}\mathbb P_T^x(E_{k,z})=1,$ dominated convergence gives
$
    \lim_{n\to\infty}
    \mathbb E_T^x[F(Z_n)]
    =
    \sum_{k,z}
    \mathbb P_T^x(E_{k,z})
    \mathbb E[F(B)]
    =\mathbb E[F(B)].
$
This proves the functional CLT.
The ordinary CLT follows
by evaluating the limiting process
at time $t=1$.
\end{proof}

\subsection{The critical regime ($\lambda=m$)}

We now consider the critical regime $\lambda=m$.
In contrast to the transient case, the
$\lambda$-biased random walk is null recurrent
for almost every Galton-Watson tree. This allows us to extend the quenched invariance principle of Peres and
Zeitouni using a considerably simpler argument. Let $\sigma_m>0$ be the deterministic constant
appearing in the critical quenched invariance
principle of \cite{PZ08}. We obtain the following extension to arbitrary starting vertices.

\begin{proposition}
\label{prop:critical_arbitrary_start}
There exists a measurable set
$\mathcal T_{\mathrm{crit}}$ of rooted trees
with $\mathbb P_{\mathrm{GW}}(T_{\mathrm{GW}}\in\mathcal T_{\mathrm{crit}})=1$ such that for every
$T\in\mathcal T_{\mathrm{crit}}$
and every $x\in T$, the $m$-biased random
walk $(Y_n^x)_{n\geq0}$ started at $x$
satisfies
\[
    \left(
    \frac{d_T(x,Y_{\lfloor nt\rfloor}^x)}
    {\sigma_m\sqrt n}
    \right)_{t\geq0}
    \xrightarrow[n\to\infty]{\mathcal D}
    (|B_t|)_{t\geq0}
\]
under $\mathbb P_T^x$, where
$(B_t)_{t\geq0}$ is a standard Brownian
motion. In particular,
\[
    \frac{d_T(x,Y_n^x)}{\sigma_m\sqrt n}
    \xrightarrow[n\to\infty]{\mathcal D}
    \mathcal L(|Z|),
\]
where $Z\sim\mathcal N(0,1)$.
\end{proposition}

\begin{proof}
By the results of \cite{PZ08},
there exists a set
$\mathcal T_{\mathrm{crit}}$
of full $\mathbb P_{\mathrm{GW}}$-measure
such that, for every
$T\in\mathcal T_{\mathrm{crit}}$,
the $m$-biased random walk on $T$
is recurrent and
\[
    \left(
    \frac{d_T(r,Y_{\lfloor nt\rfloor}^r)}
    {\sigma_m\sqrt n}
    \right)_{t\geq0}
    \xrightarrow[n\to\infty]{\mathcal D}
    (|B_t|)_{t\geq0}
\]
under $\mathbb P_T^r$. Fix such a tree $T$ and a vertex
$x\in T$. Define the first hitting
time of the root by $\tau_r:=\inf\{n\geq0:Y_n^x=r\}.$ Since the random walk is irreducible
and recurrent, we have $\mathbb P_T^x(\tau_r<\infty)=1.$ Consider the shifted process $\widetilde Y_n:=Y_{\tau_r+n}^x$ for $n\geq0.$ Since $\tau_r$ is an almost surely
finite stopping time, the strong
Markov property implies that
$(\widetilde Y_n)_{n\geq0}$
under $\mathbb P_T^x$ has the same
distribution as $(Y_n^r)_{n\geq0}$
under $\mathbb P_T^r$. Consequently,
\[
    \left(
    \frac{d_T(r,\widetilde Y_{\lfloor nt\rfloor})}
    {\sigma_m\sqrt n}
    \right)_{t\geq0}
    \xrightarrow[n\to\infty]{\mathcal D}
    (|B_t|)_{t\geq0}.
\]

It remains to compare this process
with the distance from the original
starting vertex $x$. By the reverse triangle inequality,
for every $j\geq0$ we obtain $|d_T(x,Y_j^x)-d_T(r,Y_j^x)|\leq d_T(x,r).$ Moreover, since the random walk is nearest-neighbor we have $|d_T(r,Y_j^x)-d_T(r,Y_{\tau_r+j}^x)|\leq \tau_r.$ Combining these inequalities gives
$
    \left|
    d_T(x,Y_j^x)
    -d_T(r,\widetilde Y_j)
    \right|
    \leq d_T(x,r)+\tau_r.
$

Thus, for every $T_0<\infty$,
\begin{align*}
\sup_{0\leq t\leq T_0}
\Bigg|
\frac{d_T(x,Y_{\lfloor nt\rfloor}^x)}
{\sigma_m\sqrt n}
-
\frac{d_T(r,\widetilde Y_{\lfloor nt\rfloor})}
{\sigma_m\sqrt n}
\Bigg|\leq
\frac{d_T(x,r)+\tau_r}{\sigma_m\sqrt n}
\longrightarrow0
\qquad \mathbb P_T^x\text{-a.s.}
\end{align*}

Since $\tau_r<\infty$ almost surely,
the difference between the two
rescaled processes vanishes uniformly
on compact time intervals. By Slutsky's theorem, the functional
invariance principle for
$(\widetilde Y_n)_{n\geq0}$ therefore
carries over to $(Y_n^x)_{n\geq0}$,
proving our claim.
\end{proof}

\begin{proof}[Proof of Theorem \ref{thm:main2}]
Fix $0<\lambda\leq m$. If $0<\lambda<m$, Proposition 
\ref{prop:good_tree_CLT}
shows that, for almost every
realization of $T_{\mathrm{GW}}$,
the $\lambda$-biased random walk
satisfies the same Gaussian limit
theorem from every starting vertex. If $\lambda=m$, Proposition 
\ref{prop:critical_arbitrary_start}
establishes the corresponding
statement with limiting distribution
$\mathcal L(|Z|)$, where
$Z\sim\mathcal N(0,1)$.

Consequently, in both regimes,
the assumptions of the transfer
principle in Theorem \ref{thm:main1}
are satisfied for almost every
realization of $T_{\mathrm{GW}}$. Applying the transfer theorem conditionally
on the spatial tree yields the desired claim.
\end{proof}

\section{Conclusion}

Our results
naturally raise several questions for further
research.

\textbf{Almost sure convergence.} A first question concerns the mode of convergence.
While our transfer principle establishes weak
convergence of the empirical distributions in
probability, it would be interesting to determine
whether this can be strengthened to almost sure
weak convergence. In particular, does almost sure
convergence hold for branching random walks on
Galton-Watson trees under the assumptions of
Theorem \ref{thm:main2}? More generally,
one may ask which additional properties of
the underlying random walk ensure such a
strengthening of the transfer principle.

\textbf{Functional limit theorems for the empirical measure.} Another natural direction is to investigate
functional limit theorems for the empirical
distributions. In the present work, we consider
the spatial positions of particles at a fixed
generation. However, the underlying random walk
invariance principles concern entire trajectories.
This raises the question of whether an analogous
transfer principle can be established for
empirical measures of ancestral paths, potentially
yielding Brownian and reflected-Brownian limiting
measures on path space.

\textbf{Acknowledgements.} This research was funded in whole or in part by the Austrian Science Fund (FWF) [10.55776/\allowbreak{}PAT3123425]. For open access purposes, the authors have applied a CC BY public copyright license to any author-accepted manuscript version arising from this submission.

\section*{Statement on AI use}
The ideas for the research question and the proofs in this manuscript originate with the authors. AI (ChatGPT) was subsequently used to verify the proofs, shorten the arguments and clarify the exposition. All parts of the manuscript were written by the authors, and subsequently corrected and improved via AI usage.

\begin{appendix}
    \section{Convergence-determining family of functions}
    In this section, we will show that there exists a countable family of test functions, such that convergence of the integrals of all these test functions characterizes weak convergence of measures for all finite Borel measures on $\R$. Notice that the family of piecewise linear functions compactly supported on intervals with rational endpoints, which have finitely many rational breakpoints and take rational values on these breakpoints, is countable. Denote this family by $\mathcal{F}_0$. Furthermore, $\mathcal{F}_0$ is dense in the set of compactly supported continuous functions $C_c(\R)$. Since the measures we are working with are finite, but not necessarily normed to be probability measures, we need to include the constant function to our set $\mathcal{F}_0$. Thus, let us set
    $$\mathcal{F}=\mathcal{F}_0\cup \{\mathbbm{1}_\R\}.$$
    We now show that $\mathcal{F}$ is convergence-determining for weak convergence of finite Borel measures.

    \begin{proposition}
        Let $(N_n)_{n\in\N}$ and $N$ be finite Borel measures on $\R$. If it holds that
        $$\int f dN_n\xrightarrow{n\to\infty}\int f dN\hspace{1cm}\text{for all $f\in\mathcal{F}$},$$
        then the sequence $(N_n)_{n\in\N}$ converges weakly to $N$.
    \end{proposition}

    \begin{proof}
        We first show that the measures $(N_n)_{n\in\N}$ converge vaguely to $N$, that is we show convergence of the integrals for all compactly supported continuous functions $g\in C_c(\R)$. Notice that since the constant function is in $\mathcal{F}$, we have $N_n(\R)\to N(\R)$. Specifically, it holds that $C=\sup_{n\geq 1}N_n(\R)+N(\R)$ is finite. Let us now choose some function $g\in C_c(\R)$ and $\varepsilon>0$. By density, there exists $f\in\mathcal{F}$ such that $||g-f_j||_\infty<\varepsilon$. We thus have
        $$\left\vert\int g dN_n-\int g dN\right\vert\leq \left\vert\int f dN_n-\int f dN\right\vert+\varepsilon C.$$
        Thus, it holds that $\limsup_{n\to\infty}\left\vert\int g dN_n-\int g dN\right\vert\leq\varepsilon C$. Since $\varepsilon>0$ was arbitrary, we thus have $\lim_{n\to\infty}\left\vert\int g dN_n-\int g dN\right\vert=0$, and thus $(N_n)_{n\in\N}$ converges to $N$ vaguely.

        We now show tightness of the sequnce $(N_n)_{n\in\N}$. For $R>0$, fix a test function $f_R$ that is constantly $1$ in $[-R,R]$, it vanishes outside $[-R-1,R+1]$ and is linearly interpolated inbetween. Then it follows that
        $$\limsup_{n\to\infty}N_n(|x|>R+1)\leq \limsup_{n\to\infty}\left(N_n(\R)-\int f_R dN_n\right)=N(|x|>R).$$
        Since $N$ is a finite measure, it holds that $\lim_{R\to\infty}N(|x|>R)=0$, which shows tightness of the sequence $(N_n)_{n\in\N}$. From tightness and vague convergence, it now follows that $(N_n)_{n\in\N}$ converges weakly to $N$.
    \end{proof}
\end{appendix}

\bibliographystyle{alpha}

\end{document}